\documentclass[a4paper,reqno,11pt]{amsart}

\usepackage[T1]{fontenc}
\usepackage{lmodern}
\usepackage{amsmath,amssymb,amsthm}
\usepackage{enumitem}
\usepackage{needspace}
\usepackage{hyperref}
\hypersetup{colorlinks=false,pdfborder={0 0 0}}
\usepackage[pagewise]{lineno}
\newtheorem{theorem}{Theorem}[section]
\newtheorem*{maintheorem}{Main theorem}
\newtheorem{lemma}[theorem]{Lemma}
\newtheorem{corollary}[theorem]{Corollary}
\theoremstyle{definition}
\newtheorem{assumption}[theorem]{Assumption}
\newtheorem{example}[theorem]{Example}
\theoremstyle{remark}

\makeatletter
\let\oldtocsection=\tocsection
\renewcommand{\tocsection}[3]{%
  \oldtocsection{#1}{#2}{\textbf{#3}}%
}
\let\oldtocsubsection=\tocsubsection
\renewcommand{\tocsubsection}[3]{%
  \oldtocsubsection{#1}{#2}{\hspace*{0.25em}#3}%
}
\makeatother
\makeatletter
\renewcommand{\@bibtitlestyle}{%
  \begingroup
  \let\@tocwrite\@gobbletwo
  \section*{\refname}%
  \endgroup
}
\makeatother
\newcommand{\R}{\mathbb R}
\newcommand{\cH}{\mathcal H}
\newcommand{\supp}{\operatorname{supp}}
\newcommand{\dom}{\operatorname{dom}}
\newcommand{\aref}[1]{\hyperref[ass:#1]{\textup{(A\ref*{ass:#1})}}}
\newcommand{\arange}[2]{\aref{#1}--\aref{#2}}

\usepackage{xcolor}

\title[Weyl asymptotics for Kre\u{\i}n--Feller operators]
{Weyl asymptotics for Kre\u{\i}n--Feller operators
associated with self-similar measures in higher dimensions}

\author{Yoshiyuki Endo}
\makeatletter
\g@addto@macro\@setauthors{%
  \par\vspace{6pt}
  \begin{center}
    \scriptsize
    Graduate School of Mathematics,\\
    Nagoya University, Nagoya, Japan\\[2pt]
    \texttt{endo.yoshiyuki.e2@s.mail.nagoya-u.ac.jp}\\[6pt]
    and\\[6pt]
    Institute for Dynamical Systems,\\
    Faculty 3 -- Mathematics and Computer Science,\\
    University of Bremen, Bremen, Germany\\[2pt]
    \texttt{endo@uni-bremen.de}
  \end{center}
}
\makeatother
\begin{document}

\begin{abstract}
Weyl asymptotics are established for Dirichlet and Neumann
Kre\u{\i}n--Feller operators associated with self-similar
measures in higher dimensions under a non-arithmetic
scaling assumption.
The proof combines self-similar bracketing,
finite-rank approximation of harmonic functions,
and the key renewal theorem applied to the first Riesz mean.
\end{abstract}
\maketitle

\begingroup
\small
\tableofcontents
\endgroup

\section{Introduction}

Kre\u{\i}n--Feller operators can be defined
through the Dirichlet energy on a Sobolev space,
with $L^2(\nu)$ as the underlying Hilbert space
for a given measure $\nu$.
When $\nu$ is Lebesgue measure on the domain, they coincide with the
ordinary Laplacian subject to the corresponding boundary conditions.

Under suitable assumptions, these operators are non-negative
and self-adjoint with compact resolvent.
Their eigenvalue counting functions give a measure-dependent
analogue of the classical spectral counting problem for the
Laplacian~\cite{Wey12}.

The spectral theory of these operators originates in the work of
Kre\u{\i}n~\cite{Kre51} and Feller~\cite{Fel57} and was initially
developed primarily for measures on the real line.
Solomyak and Verbitsky~\cite{SV95} subsequently obtained refined
asymptotic results for self-similar measures on the real line,
with distinct behaviour in the arithmetic and non-arithmetic cases.
Freiberg~\cite{Fr11} gave a renewal-theoretic refinement for
generalised Kre\u{\i}n--Feller operators associated with measures
on the real line.
Kesseb\"ohmer and Niemann~\cite{KN22a} related spectral dimensions
for finite Borel measures on the line to their $L^q$-spectra
and constructed examples for which the spectral dimension does not exist.
They also studied weak Gibbs measures on self-conformal sets,
establishing spectral dimensions with or without overlaps
and two-sided power bounds for eigenvalue counting functions
under suitable separation and regularity assumptions~\cite{KN22b}.

The present paper concerns measures on $\R^d$ with $d\ge2$.
For self-similar measures in these dimensions, Naimark and
Solomyak~\cite{NS95} established compact embedding results and,
under suitable hypotheses, two-sided power bounds for the
eigenvalue distribution.
Ngai and Xie~\cite{NX21} used a vector-valued renewal theorem to study
spectral dimensions for a class of graph-directed self-similar measures.
More recently, Kesseb\"ohmer and Niemann~\cite{KN22c} studied spectral
dimensions of Kre\u{\i}n--Feller operators associated with more general
finite Borel measures.
Using spectral partition functions, they obtained conditions for the
existence of spectral dimensions and constructed examples where
these dimensions do not exist.

Let $d\ge2$, and let $Q\subset\R^d$ be a non-empty bounded connected
open set satisfying the $L^2$-Poincar\'e--Wirtinger inequality.
Let $S_1,\ldots,S_m$, where $m\ge2$, be contracting similarities
with contraction ratios $r_1,\ldots,r_m$ such that the open sets
$S_i(Q)$ are pairwise disjoint and contained in $Q$.
We choose positive weights $p_1,\ldots,p_m$ with
$\sum_{i=1}^m p_i=1$, and let $\nu$ be the self-similar probability
measure~\cite{Hut81} satisfying
\[
 \nu=\sum_{i=1}^m p_i\,(S_i)_*\nu,
\]
where $(S_i)_*\nu$ denotes the push-forward of $\nu$ under $S_i$.
We write $K:=\supp\nu$ and assume that $K$ is compactly contained in $Q$.
For every $i\in\{1,\ldots,m\}$, we define
\[
 a_i:=p_ir_i^{2-d}
\]
and assume that $0<a_i<1$.
We let $s>0$ be the unique solution of $\sum_{i=1}^m a_i^s=1$.
These assumptions are stated precisely as
\arange{domain}{support} in Section~\ref{sec:setting}.

We write $N_D$ and $N_N$ for the eigenvalue counting functions of
the Dirichlet and Neumann Kre\u{\i}n--Feller operators, respectively.
The Neumann zero eigenvalue is included in $N_N$.
Self-similar scaling and bracketing give constants $c_0,C_0>0$ such that
\[
 c_0\lambda^s\le N_D(\lambda)\le N_N(\lambda)
 \le C_0\lambda^s
\]
for all sufficiently large $\lambda$, as established in
Corollary~\ref{cor:power}.
These bounds identify the growth exponent $s$, but do not imply
convergence of $\lambda^{-s}N_D(\lambda)$ or
$\lambda^{-s}N_N(\lambda)$.
Our aim is to establish Weyl asymptotics for both counting
functions with a common positive leading coefficient.

The non-arithmetic assumption \aref{nonarith} requires that the
additive subgroup of $\R$ generated by
$-\log a_1,\ldots,-\log a_m$ is dense in $\R$.
Our main result is the following.

\begin{maintheorem}[Weyl asymptotics, Theorem~\ref{thm:main}]
Under \arange{domain}{nonarith}, there exists a constant $C>0$ such that
\[
 N_D(\lambda)\sim N_N(\lambda)\sim C\lambda^s
\]
as $\lambda\to\infty$.
\end{maintheorem}

For measures and domains satisfying the assumptions of this paper,
the result strengthens the two-sided power bounds of Naimark and
Solomyak~\cite{NS95} to a precise asymptotic formula with a positive
leading coefficient.
Examples satisfying these assumptions are given in Section~\ref{sec:examples}.

The proof combines renewal theory with a Dirichlet--Neumann comparison.
The self-similar bracketing inequalities yield a renewal equation for
the Dirichlet counting function.
The key renewal theorem requires direct Riemann integrability
of the logarithmically rescaled forcing term.
The two-sided power bounds alone do not establish direct Riemann
integrability, since they do not control concentrations of eigenvalues
in short intervals.
We therefore pass to the first Riesz means.
For $B\in\{D,N\}$ and $\lambda\ge0$, we define
\[
M_B(\lambda):=\int_0^\lambda N_B(t)\,dt.
\]
Integrating the bracketing inequalities yields a renewal equation for $M_D$.

To control the forcing term of the Riesz-mean renewal equation,
we combine the harmonic decomposition of Sobolev functions with
finite-rank approximation of the restrictions of weakly harmonic
functions to $K$.
The resulting Dirichlet--Neumann comparison bounds the Neumann
counting function by the Dirichlet counting function at a slightly
larger spectral parameter plus a lower-order error term.
Integrating the comparison and using monotonicity allows us to
estimate the difference of the first Riesz means without pointwise
control of eigenvalue concentrations in short intervals.
We obtain
\[
M_N(\lambda)-M_D(\lambda)=O(\lambda^{s+3/4})
\]
as $\lambda\to\infty$.
Together with the bracketing inequalities, this estimate gives
exponential decay of the logarithmically rescaled forcing term
at positive infinity.
Since the forcing term is continuous and vanishes on a left
half-line, it is directly Riemann integrable.
The key renewal theorem~\cite{Fel71} yields the Dirichlet
Riesz-mean asymptotics, and the Dirichlet--Neumann comparison
gives the same asymptotics for the Neumann Riesz mean.
Finally, monotonicity of the counting functions gives the main theorem.

The remainder of the paper is organised as follows.
Section~\ref{sec:setting} introduces the Dirichlet and Neumann
Kre\u{\i}n--Feller operators and establishes the basic spectral estimates.
Section~\ref{sec:weyl} proves the main theorem.
Section~\ref{sec:examples} presents examples satisfying the assumptions
of the paper.
Appendix~\ref{app:proofs} contains proofs of the auxiliary results
stated in Section~\ref{sec:setting}.

\section{Setting and basic estimates}
\label{sec:setting}

In this section, we state the assumptions on the
ambient domain and the self-similar measure,
construct the Dirichlet and Neumann
Kre\u{\i}n--Feller operators, and present the
scaling relation, Dirichlet--Neumann bracketing
inequalities and two-sided power bounds for
the eigenvalue counting functions.
The proofs of the lemmas and corollary
are given in Appendix~\ref{app:proofs}.

All Sobolev spaces considered in this paper consist of real-valued
functions, and all forms are real bilinear forms. We write $|Q|$ for the
Lebesgue measure of $Q$ and define
$(f)_Q:=|Q|^{-1}\int_Q f\,dx$ for $f\in L^1(Q)$.
We write $A\Subset U$ when $\overline A$ is compact and contained
in $U$.
For a Borel measure $\mu$ and a similarity $S$, the push-forward
$S_*\mu$ is defined by
$(S_*\mu)(E):=\mu(S^{-1}(E))$
for every Borel set $E\subset\R^d$.

\begin{assumption}\label{ass:setting}
Unless explicitly stated otherwise, we assume
\arange{domain}{nonarith} throughout the paper.
\begin{enumerate}[label=\textup{(A\arabic*)},ref=\arabic*,leftmargin=*,itemsep=0.45em,beginpenalty=10000]
\item\label{ass:domain}
The integer $d$ satisfies $d\ge2$, and $Q\subset\R^d$ is a
non-empty bounded connected open set.

\begin{samepage}
\item\label{ass:poincare}
The domain $Q$ satisfies the Poincar\'e--Wirtinger inequality.
That is, there exists a constant $C_{\mathrm{PW}}>0$ such that, for every $f\in H^1(Q)$, we have
\[
 \|f-(f)_Q\|_{L^2(Q)}
 \le C_{\mathrm{PW}}\|\nabla f\|_{L^2(Q)}.
\]
\end{samepage}

\begin{samepage}
\item\label{ass:similarities}
There exist an integer $m\ge2$ and similarities
$S_1,\ldots,S_m$ with the following properties.
For every $i\in\{1,\ldots,m\}$, there exist
$r_i\in(0,1)$, an orthogonal linear map $O_i$ on $\R^d$
and $b_i\in\R^d$ such that
\[
 S_i(x)=r_iO_ix+b_i
\]
for every $x\in\R^d$.
For every $i\in\{1,\ldots,m\}$, we have $S_i(Q)\subset Q$.
For all distinct $i,j\in\{1,\ldots,m\}$, we have
\[
 S_i(Q)\cap S_j(Q)=\varnothing.
\]
\end{samepage}

\item\label{ass:measure}
There exist weights $p_1,\ldots,p_m>0$ and a Borel
probability measure $\nu$ on $\R^d$ such that
\[
 \sum_{i=1}^m p_i=1,\qquad
 \nu=\sum_{i=1}^m p_i(S_i)_*\nu.
\]

\item\label{ass:scaling}
For every $i\in\{1,\ldots,m\}$, the scaling factor
$a_i:=p_ir_i^{2-d}$ satisfies $0<a_i<1$.

\item\label{ass:support}
The support $K:=\supp\nu$ satisfies $K\Subset Q$.

\item\label{ass:nonarith}
The additive subgroup generated by the numbers $-\log a_i$ is
dense in $\R$, that is,
$\overline{\sum_{i=1}^m\mathbb Z(-\log a_i)}=\R$.
\end{enumerate}
\end{assumption}

By \aref{similarities} and \aref{measure}, we have
$K=\bigcup_{i=1}^m S_i(K)$.
By \aref{similarities} and \aref{support}, we have
$S_i(K)\Subset S_i(Q)$ for every $i\in\{1,\ldots,m\}$,
and the sets $S_1(K),\ldots,S_m(K)$ are pairwise disjoint.
For every word $w=(i_1,\ldots,i_n)$,
the set $S_{i_1}\circ\cdots\circ S_{i_n}(K)$
has measure at most $(\max_i p_i)^n$.
Hence $\nu$ is non-atomic, so $K$ is infinite
and $L^2(\nu)$ is infinite-dimensional.
There is a unique $s>0$ such that $\sum_{i=1}^m a_i^s=1$. For $d=2$, we have $a_i=p_i$ and $s=1$.

We use \cite[Proposition~1]{NS95} to obtain a compact operator
from $H^1(\R^d)$ to $L^2(\nu)$ and then localise it to $Q$.
The following lemmas collect the properties needed for the
construction of the Dirichlet and Neumann operators.

\begin{lemma}\label{lem:ns-compact}
The following assertions hold.
\begin{enumerate}[label=\textup{(\roman*)},leftmargin=*,
                   itemsep=0.35em]
\item
There exists a unique bounded linear operator
$\iota_\nu:H^1(\R^d)\to L^2(\nu)$ such that, for every
$F\in C^\infty(\R^d)\cap H^1(\R^d)$, we have
$\iota_\nu F=F|_K$.
This operator is compact.

\item
For every $F\in H^1(\R^d)$ and
$\psi\in C_c^\infty(\R^d)$, we have
$\iota_\nu(\psi F)=\psi|_K\,\iota_\nu F$.
\end{enumerate}
\end{lemma}

\begin{lemma}\label{lem:trace}
The following assertions hold.
\begin{enumerate}[label=\textup{(\roman*)},leftmargin=*,
                  itemsep=0.35em]
\item
There exists a unique bounded linear operator
$\iota_N:H^1(Q)\to L^2(\nu)$ such that,
for every $f\in H^1(Q)$ admitting a smooth
representative on an open neighbourhood of $K$,
we have $\iota_N f=f|_K$,
where $f|_K$ denotes the restriction of that representative.
This operator is compact.

\item
If $f,g\in H^1(Q)$ agree almost everywhere
on an open neighbourhood of $K$, then we have $\iota_N f=\iota_N g$.

\item
For every $f\in H^1(Q)$ and every
$\psi\in C^\infty(\R^d)$ whose derivatives
up to order one are bounded near
$\overline Q$, we have
$\iota_N(\psi f)=\psi|_K\,\iota_N f$.

\item
The restriction $\iota_D:=\iota_N|_{H_0^1(Q)}$
is uniquely determined, compact and satisfies
the multiplier identity in \textup{(iii)} for every
$f\in H_0^1(Q)$ and every such $\psi$.
\end{enumerate}
\end{lemma}

We next define the energy forms associated with
the Dirichlet and Neumann Kre\u{\i}n--Feller operators.
The construction follows the form approach described in
\cite{KN22c}.

For $B\in\{D,N\}$, where $D$ and $N$ stand for
Dirichlet and Neumann boundary conditions, respectively,
we set $H_D:=H_0^1(Q)$, $H_N:=H^1(Q)$ and $Z_B:=\ker\iota_B$.
We set
\[
 V_B:=\left\{f\in H_B:\int_Q\nabla f\cdot\nabla u\,dx=0
 \text{ for every }u\in Z_B\right\}.
\]
For $f\in H_B$, we set
\begin{equation*}
 \|f\|_{\nu,B}^2:=\int_Q|\nabla f|^2\,dx+
 \|\iota_B f\|_{L^2(\nu)}^2.
\end{equation*}
For all $f,g\in V_B$, we specify the form $\mathcal E_B$ with
domain $\iota_B(V_B)$ by
\[
 \mathcal E_B(\iota_B f,\iota_Bg):=\int_Q\nabla f\cdot\nabla g\,dx.
\]

\begin{lemma}\label{lem:energy-form}
For every $B\in\{D,N\}$, the following hold.
\begin{enumerate}[label=\textup{(\roman*)},leftmargin=*,
                  itemsep=0.35em]
\item
The norm $\|\cdot\|_{\nu,B}$ is equivalent to the
$H^1(Q)$ norm on $H_B$.

\item
With respect to the inner product associated with
$\|\cdot\|_{\nu,B}$, we have the orthogonal decomposition
\[
 H_B=V_B\oplus Z_B.
\]

\item
The form $\mathcal E_B$ is well-defined and
non-negative on $\iota_B(V_B)$.

\item
The domain $\dom\mathcal E_B$ is dense in $L^2(\nu)$.

\item
The form $\mathcal E_B$ is closed on $L^2(\nu)$.

\item
The embedding of $\dom\mathcal E_B$, equipped with
the form norm, into $L^2(\nu)$ is compact.
\end{enumerate}
\end{lemma}

By Lemma~\ref{lem:energy-form}, $\mathcal E_B$ is a
densely defined, non-negative, closed form on $L^2(\nu)$,
and its form-domain embedding is compact.
For $B\in\{D,N\}$, we write $-\Delta_{\nu,B}$ for the non-negative self-adjoint operator associated
with $\mathcal E_B$.
We call $-\Delta_{\nu,D}$ and $-\Delta_{\nu,N}$
the Dirichlet and Neumann Kre\u{\i}n--Feller
operators associated with $\nu$ on $Q$, respectively.
Both operators have compact resolvent.
We denote the eigenvalues
of $-\Delta_{\nu,B}$, repeated according to
multiplicity and arranged in non-decreasing order,
by $(\lambda_n^B)_{n\ge1}$.

For $f\in H_B$, we define the Rayleigh quotient by
\[
 R_{\nu,B}(f):=
 \begin{cases}
 \displaystyle
 \frac{\int_Q|\nabla f|^2\,dx}
 {\|\iota_Bf\|_{L^2(\nu)}^2},
 &\iota_Bf\ne0,\\[1ex]
 +\infty,&\iota_Bf=0.
 \end{cases}
\]
For every integer $n\ge1$,
the min--max principle gives
\[
 \lambda_n^B
 =\inf_{\substack{G\subset H_B\\\dim G=n}}
 \sup_{f\in G\setminus\{0\}}R_{\nu,B}(f).
\]

By the Poincar\'e inequality on $H_0^1(Q)$
and the boundedness of $\iota_D$, the Dirichlet
Rayleigh quotient is bounded below by a positive
constant on $H_0^1(Q)\setminus\{0\}$.
The min--max principle therefore gives $\lambda_1^D>0$.
By \aref{domain}, $Q$ is connected, so the
functions in $H^1(Q)$ with zero gradient
are precisely the constants.
By Lemma~\ref{lem:trace}\textup{(i)},
we have $\iota_N1=1$.
Hence the Neumann zero eigenvalue is simple.
In summary, we have $0<\lambda_1^D$ and
$\lambda_1^N=0<\lambda_2^N$.
Since $L^2(\nu)$ is infinite-dimensional
and both operators have compact resolvent,
their eigenvalue sequences tend to infinity.
For $\lambda\ge0$, we define the eigenvalue counting function by
\[
N_B(\lambda):=\#\{n\ge1:\lambda_n^B\le\lambda\}.
\]

For each $i\in\{1,\ldots,m\}$, we set
$Q_i:=S_i(Q)$ and $\nu_i:=\nu|_{Q_i}$.
By \aref{similarities}, \aref{measure}
and \aref{support}, we have
\[
 \nu_i=p_i(S_i)_*\nu,\qquad
 \nu_i(Q_i)=p_i,\qquad
 \supp\nu_i=S_i(K)\Subset Q_i.
\]
For $B\in\{D,N\}$, we set $H_D(Q_i):=H_0^1(Q_i)$
and $H_N(Q_i):=H^1(Q_i)$.
We define $\iota_{B,i}:H_B(Q_i)\to L^2(\nu_i)$ by
\[
 \iota_{B,i}f
 :=\bigl(\iota_B(f\circ S_i)\bigr)\circ S_i^{-1}.
\]
Composition with $S_i$ is an isomorphism
from $H_B(Q_i)$ onto $H_B$.
Since $\nu_i=p_i(S_i)_*\nu$ and
$\iota_B$ is compact, $\iota_{B,i}$
is compact.

The domain $Q_i$ satisfies the
Poincar\'e--Wirtinger inequality by
\aref{poincare} and similarity.
The proof of Lemma~\ref{lem:energy-form}
also applies to $(Q_i,\nu_i)$ after replacing
the normalisation $\nu(Q)=1$ by $\nu_i(Q_i)=p_i>0$.

We define
\[
 V_{B,i}
 :=\left\{f\in H_B(Q_i):
 \int_{Q_i}\nabla f\cdot\nabla z\,dx=0
 \text{ for every }z\in\ker\iota_{B,i}\right\}.
\]
We define the local form $\mathcal E_{B,i}$ on
$L^2(\nu_i)$ with domain
\(
 \dom\mathcal E_{B,i}:=\iota_{B,i}(V_{B,i}).
\)
For all $f,g\in V_{B,i}$, we set
\[
 \mathcal E_{B,i}(\iota_{B,i}f,\iota_{B,i}g)
 :=\int_{Q_i}\nabla f\cdot\nabla g\,dx.
\]
This form is densely defined, non-negative
and closed, and its form-domain embedding
is compact.
We denote the associated non-negative self-adjoint operator
on $L^2(\nu_i)$ by $-\Delta_{\nu_i,B}$.
For $\lambda\ge0$, we write $N_{B,i}(\lambda)$
for the number of eigenvalues of $-\Delta_{\nu_i,B}$
not exceeding $\lambda$, counted with multiplicity.

The similarities relate the local and global
energy forms and measure norms.
This yields the following spectral scaling relation.

\begin{lemma}\label{lem:scaling}
For every $B\in\{D,N\}$, every
$i\in\{1,\ldots,m\}$ and every $\lambda\ge0$,
we have $N_{B,i}(\lambda)=N_B(a_i\lambda)$.
\end{lemma}

\begin{lemma}[Dirichlet--Neumann bracketing for counting functions]
\label{lem:bracketing}
For every $\lambda\ge0$, we have
\[
 \sum_{i=1}^mN_D(a_i\lambda)
 \le N_D(\lambda)\le N_N(\lambda)
 \le\sum_{i=1}^mN_N(a_i\lambda).
\]
\end{lemma}

The bracketing inequalities yield two-sided power bounds
for the eigenvalue counting functions.

\begin{corollary}\label{cor:power}
There exist constants $c_0,C_0,\lambda_0>0$ such that,
for every $\lambda\ge\lambda_0$, we have
\[
 c_0\lambda^s\le N_D(\lambda)\le N_N(\lambda)
 \le C_0\lambda^s.
\]
In particular, we have
\[
 \lim_{\lambda\to\infty}
 \frac{\log N_D(\lambda)}{\log\lambda}
 =
 \lim_{\lambda\to\infty}
 \frac{\log N_N(\lambda)}{\log\lambda}
 =s.
\]
\end{corollary}

All results in this section hold under
\arange{domain}{support} and do not require
the non-arithmetic assumption \aref{nonarith}.

\section{Weyl asymptotics}
\label{sec:weyl}
In this section, we prove Theorem~\ref{thm:main}
by combining a renewal equation for the first Riesz mean
with a Dirichlet--Neumann comparison based on
finite-rank approximation of harmonic functions.

For $B\in\{D,N\}$, we define the first Riesz mean by
\[
M_B(\lambda):=\int_0^\lambda N_B(t)\,dt
\]
for $\lambda\ge0$.
Integrating the inequalities in Lemma~\ref{lem:bracketing}
and changing variables gives
\[
 \sum_{i=1}^m a_i^{-1}M_D(a_i\lambda)
 \le M_D(\lambda)\le M_N(\lambda)
 \le\sum_{i=1}^m a_i^{-1}M_N(a_i\lambda)
\]
for every $\lambda\ge0$.
We define
\[
 \Psi(\lambda):=M_D(\lambda)
 -\sum_{i=1}^m a_i^{-1}M_D(a_i\lambda).
\]
For $t\in\R$, we define 
\[
 F(t):=e^{-(s+1)t}M_D(e^t),
 \qquad
 g(t):=e^{-(s+1)t}\Psi(e^t).
\]
With these definitions, we obtain a renewal equation.

\begin{lemma}[Renewal equation for Riesz means]
\label{lem:riesz-equation}
The function $\Psi$ is locally absolutely continuous, non-negative and
non-decreasing.
For every $t\in\R$, we have
\[
 F(t)=g(t)+\sum_{i=1}^m a_i^sF(t+\log a_i).
\]
\end{lemma}

\begin{proof}
The integrated bracketing inequalities give $\Psi(\lambda)\ge0$.
Since each $M_B$ is locally absolutely continuous,
the definition of $\Psi$ shows that $\Psi$ is locally
absolutely continuous. By Lemma~\ref{lem:bracketing},
for almost every $\lambda>0$ we have
$\Psi'(\lambda)=N_D(\lambda)-\sum_iN_D(a_i\lambda)\ge0$.
Finally,
\[
 e^{-(s+1)t}a_i^{-1}M_D(a_ie^t)
 =a_i^sF(t+\log a_i),
\]
so the renewal equation follows from the definition of $\Psi$.
\end{proof}

To determine the asymptotic behaviour of $F(t)$ as
$t\to\infty$, we apply the key renewal theorem to
the equation in Lemma~\ref{lem:riesz-equation}.
We recall its statement here.

\begin{theorem}[Key renewal theorem {\cite[Chapter~XI]{Fel71}}]
\label{thm:key-renewal}
Let $\mu$ be a probability measure on $(0,\infty)$,
and let $g,F:\R\to[0,\infty)$.
Assume that
\begin{enumerate}[label=\textup{(\roman*)},ref=\roman*,leftmargin=*,
                  itemsep=0.35em]
\item\label{kr:measure}
The additive subgroup generated by $\supp\mu$ is dense
in $\R$, and
\[
 0<\int_0^\infty u\,d\mu(u)<\infty.
\]

\item\label{kr:forcing}
The function $g$ is directly Riemann integrable.
There exists $t_g\in\R$ such that $g(t)=0$
for every $t\le t_g$.

\item\label{kr:solution}
The function $F$ is locally bounded and measurable.
There exists $t_F\in\R$ such that $F(t)=0$
for every $t\le t_F$.

\item\label{kr:equation}
For every $t\in\R$, we have
\[
F(t)=g(t)+\int_0^\infty F(t-u)\,d\mu(u).
\]
\end{enumerate}
Then we have
\[
 \lim_{t\to\infty}F(t)
 =\frac{\displaystyle\int_\R g(u)\,du}
       {\displaystyle\int_0^\infty u\,d\mu(u)}.
\]
\end{theorem}

To apply Theorem~\ref{thm:key-renewal}
to the equation in Lemma~\ref{lem:riesz-equation},
we need to prove that $g$ is directly Riemann integrable,
as required by condition~\textup{(\ref{kr:forcing})}.
For this purpose, we establish a power-law bound for
$M_N(\lambda)-M_D(\lambda)$ of order strictly less
than $\lambda^{s+1}$.

We define the weakly harmonic subspace by
\[
 \cH(Q):=\left\{h\in H^1(Q)\ \middle|\
 \int_Q\nabla h\cdot\nabla\varphi\,dx=0
 \text{ for every }\varphi\in H_0^1(Q)\right\}.
\]
By the Poincar\'e inequality on $H_0^1(Q)$
and the Lax--Milgram theorem, each $f\in H^1(Q)$
determines a unique
$v\in H_0^1(Q)$ such that, for every $\varphi\in H_0^1(Q)$, we have
\[
 \int_Q\nabla v\cdot\nabla\varphi\,dx
 =\int_Q\nabla f\cdot\nabla\varphi\,dx.
\]
The difference $h:=f-v$ is weakly harmonic.
Hence, for every $f\in H^1(Q)$, there exist unique
$v\in H_0^1(Q)$ and $h\in\cH(Q)$ such that
\[
 f=v+h.
\]
This decomposition is energy-orthogonal, so we have
\[
 \|\nabla f\|_{L^2(Q)}^2
 =\|\nabla v\|_{L^2(Q)}^2+\|\nabla h\|_{L^2(Q)}^2.
\]

We define
\[
 \cH_0(Q):=\left\{h\in\cH(Q)\ \middle|\ \int_Qh\,dx=0\right\}.
\]
For every $h\in\cH_0(Q)$, we set
\[
 \|h\|_{\cH_0}:=\|\nabla h\|_{L^2(Q)}.
\]
The Poincar\'e--Wirtinger inequality \aref{poincare} implies that
$\|\cdot\|_{\cH_0}$ is a norm equivalent to the $H^1(Q)$ norm
on $\cH_0(Q)$.
For every $\varphi\in H_0^1(Q)$, the map
$h\mapsto\int_Q\nabla h\cdot\nabla\varphi\,dx$
is continuous on $H^1(Q)$, so $\cH(Q)$ is closed in $H^1(Q)$.
The continuity of $h\mapsto\int_Qh\,dx$ then shows that
$\cH_0(Q)$ is closed in $H^1(Q)$.
Consequently, $\cH_0(Q)$ is complete under the norm
$\|\cdot\|_{\cH_0}$ and is a Hilbert space.

The following finite-rank approximation will be used
to compare the Dirichlet and Neumann counting functions.

\begin{lemma}\label{lem:harmonic-approx}
There exist a constant $C>0$ and a sequence
$(A_n)_{n\ge1}$ of bounded linear operators
from $\cH_0(Q)$ to $L^2(\nu)$ such that,
for every integer $n\ge1$ and every
$h\in\cH_0(Q)$, we have
\[
 \operatorname{rank}A_n<n,
 \qquad
 \|\iota_Nh-A_nh\|_{L^2(\nu)}
 \le Cn^{-1}\|h\|_{\cH_0}.
\]
\end{lemma}

\begin{proof}
By interior regularity, every $h\in\cH_0(Q)$
has a smooth harmonic representative on $Q$.
We construct $A_nh$ from the Taylor polynomials
of this representative.

By \aref{support}, we may choose an open set $U$
with $K\Subset U\Subset Q$.
Since $K\Subset U$, we may choose $\ell_0\in(0,1]$
such that the closure of every grid cube of side length
$\ell\le\ell_0$ meeting $K$ is contained in $U$.

Since $K$ is bounded, we may choose $C_1>0$
such that, for every $0<\ell\le\ell_0$,
the space of piecewise polynomials of degree
at most $d-1$ on the grid cubes meeting $K$,
restricted to $K$, has dimension
at most $C_1\ell^{-d}$.

We set $L:=(2C_1)^{1/d}$.
For each integer $n\ge1$, we set
\(
 \ell_n:=Ln^{-1/d}.
\)
We choose an integer $n_0\ge1$ such that
$\ell_n\le\ell_0$ for every $n\ge n_0$.
For each $n\ge n_0$, we partition $\R^d$ into
half-open grid cubes of side length $\ell_n$.
For every cube $J$ meeting $K$, we write $c_J$
for its centre and set
\[
 (A_nh)(x):=
 \sum_{|\beta|\le d-1}
 \frac{D^\beta h(c_J)}{\beta!}(x-c_J)^\beta,
 \qquad x\in J\cap K,
\]
where the derivatives are taken from the smooth
harmonic representative of $h$.
For $1\le n<n_0$, we set $A_n:=0$.

We now verify the required properties.
By the interior derivative estimates for harmonic
functions and \aref{poincare}, we may choose $C_0>0$
such that
\[
 \max_{|\beta|\le d}\sup_{x\in U}|D^\beta h(x)|
 \le C_0\|h\|_{\cH_0}
\]
for every $h\in\cH_0(Q)$.
Since the Taylor coefficients are bounded linear
functionals of $h$ and only finitely many grid cubes
meet $K$, each $A_n$ is a bounded linear operator
from $\cH_0(Q)$ to $L^2(\nu)$.

We first estimate the rank of $A_n$.
By the choice of $C_1$, for every $n\ge n_0$,
the range of $A_n$ lies in a space
of dimension at most $C_1\ell_n^{-d}$.
Hence
\[
 \operatorname{rank}A_n
 \le C_1\ell_n^{-d}
 =C_1L^{-d}n
 =\frac{n}{2}<n.
\]
For $1\le n<n_0$, we have
$\operatorname{rank}A_n=0<n$.

We next estimate the approximation error.
By Lemma~\ref{lem:trace}\textup{(i)},
we have $\iota_Nh=h|_K$.
For every $n\ge n_0$, every grid cube $J$ meeting $K$
and every $x\in J\cap K$, the line segment joining
$c_J$ to $x$ is contained in $\overline J\subset U$.
Since $|x-c_J|\le\sqrt d\,\ell_n$,
Taylor's theorem and the derivative estimate
allow us to choose $C_2>0$, independent of $n$ and $h$,
such that, for every $n\ge n_0$ and every $x\in K$, we have
\[
 |h(x)-(A_nh)(x)|
 \le C_2\ell_n^d\|h\|_{\cH_0}.
\]
Since $\nu(K)=1$, we obtain
\[
 \|\iota_Nh-A_nh\|_{L^2(\nu)}
 \le C_2\ell_n^d\|h\|_{\cH_0}
 =2C_1C_2n^{-1}\|h\|_{\cH_0}.
\]

For $1\le n<n_0$, the derivative estimate
and $\nu(K)=1$ give
\[
 \|\iota_Nh-A_nh\|_{L^2(\nu)}
 =\|\iota_Nh\|_{L^2(\nu)}
 \le C_0\|h\|_{\cH_0}
 \le C_0n_0n^{-1}\|h\|_{\cH_0}.
\]
Thus the assertion holds with
$C:=\max\{2C_1C_2,C_0n_0\}$.
\end{proof}

We use Lemma~\ref{lem:harmonic-approx} to control
the harmonic components of Neumann trial functions
and obtain the following comparison.

\begin{lemma}\label{lem:ND-comparison}
There exist constants $c>0$ and $\Lambda\ge1$
such that, for every $\lambda\ge\Lambda$, we have
\[
 N_N(\lambda)
 \le N_D\!\left(
 \lambda(1-c\lambda^{-1/4})^{-2}
 \right)
 +2\lambda^{3/4}.
\]
\end{lemma}

\begin{proof}
By Lemma~\ref{lem:harmonic-approx}, we may fix
$c>0$ and a sequence $(A_n)_{n\ge1}$
of bounded linear operators from $\cH_0(Q)$
to $L^2(\nu)$ such that
\[
 \operatorname{rank}A_n<n,
 \qquad
 \|\iota_Nh-A_nh\|_{L^2(\nu)}
 \le cn^{-1}\|h\|_{\cH_0}
\]
for every integer $n\ge1$ and every
$h\in\cH_0(Q)$.
We choose $\Lambda\ge1$ such that
$c\Lambda^{-1/4}\le\frac{1}{2}$.

We fix $\lambda\ge\Lambda$ and set
$n:=\lceil\lambda^{3/4}\rceil$.
Let $G_\lambda\subset V_N$ be the preimage
under $\iota_N$ of the span of the Neumann
eigenfunctions with eigenvalues not exceeding
$\lambda$.
By Lemma~\ref{lem:energy-form}\textup{(ii)},
$\iota_N$ is injective on $V_N$ and every Neumann
eigenfunction admits a representative in $V_N$.
Hence $\dim G_\lambda=N_N(\lambda)$.
By the definition of $G_\lambda$, every $f\in G_\lambda$ satisfies
\[
 \|\nabla f\|_{L^2(Q)}^2
 \le\lambda\|\iota_Nf\|_{L^2(\nu)}^2.
\]

For each $f\in G_\lambda$, we write
$f=v+h$ for its harmonic decomposition,
where $v\in H_0^1(Q)$ and $h\in\cH(Q)$.
Both components depend linearly on $f$, and
\[
 \|\nabla f\|_{L^2(Q)}^2
 =\|\nabla v\|_{L^2(Q)}^2
  +\|\nabla h\|_{L^2(Q)}^2.
\]
We define
\[
 W_\lambda:=
 \left\{
 f\in G_\lambda:
 f=v+h,\quad
 v\in H_0^1(Q),\quad
 h\in\cH_0(Q),\quad
 A_nh=0
 \right\}.
\]
The mean-zero condition has codimension at most
one in $G_\lambda$, and on the resulting subspace the condition
$A_nh=0$ has codimension at most $\operatorname{rank}A_n<n$.
Consequently, we have
\(
 \dim W_\lambda\ge N_N(\lambda)-n.
\)

For every $f\in W_\lambda$, we have
$h\in\cH_0(Q)$ and $A_nh=0$.
Using the approximation bound, the energy identity,
the energy estimate on $G_\lambda$ and
$n\ge\lambda^{3/4}$, we obtain
\[
\begin{aligned}
 \|\iota_Nh\|_{L^2(\nu)}
 &=\|\iota_Nh-A_nh\|_{L^2(\nu)}\\
 &\le cn^{-1}\|\nabla h\|_{L^2(Q)}\\
 &\le cn^{-1}\|\nabla f\|_{L^2(Q)}\\
 &\le cn^{-1}\lambda^{1/2}
       \|\iota_Nf\|_{L^2(\nu)}\\
 &\le c\lambda^{-1/4}
       \|\iota_Nf\|_{L^2(\nu)}.
\end{aligned}
\]
Since $\iota_Nf=\iota_Dv+\iota_Nh$,
the triangle inequality yields
\[
 \|\iota_Dv\|_{L^2(\nu)}
 \ge(1-c\lambda^{-1/4})
       \|\iota_Nf\|_{L^2(\nu)}.
\]
By the choice of $\Lambda$, we have
$1-c\lambda^{-1/4}\ge\frac{1}{2}$.

The linear map $f\mapsto v$ is injective
on $W_\lambda$.
Indeed, if $v=0$, the preceding inequality
gives $\iota_Nf=0$.
Since $f\in V_N$ and $\iota_N$ is injective
on $V_N$, we obtain $f=0$.

For every $f\in W_\lambda\setminus\{0\}$,
we have $\iota_Nf\ne0$ and hence $\iota_Dv\ne0$.
By the energy identity, the preceding norm estimate
and the definition of $G_\lambda$, we obtain
\[
\begin{aligned}
 R_{\nu,D}(v)
 &\le
 \frac{\|\nabla f\|_{L^2(Q)}^2}
 {(1-c\lambda^{-1/4})^2
  \|\iota_Nf\|_{L^2(\nu)}^2}\\
 &\le\lambda(1-c\lambda^{-1/4})^{-2}.
\end{aligned}
\]
Thus the image of $W_\lambda$ under $f\mapsto v$
is a subspace of $H_0^1(Q)$ of dimension
$\dim W_\lambda$, on which every non-zero
element has Dirichlet Rayleigh quotient
at most $\lambda(1-c\lambda^{-1/4})^{-2}$.
Combining the dimension estimate for $W_\lambda$
with the min--max principle, we obtain
\[
 N_N(\lambda)-n
 \le\dim W_\lambda
 \le N_D\!\left(
 \lambda(1-c\lambda^{-1/4})^{-2}
 \right).
\]
Since $\lambda\ge1$, we have
\[
 n=\lceil\lambda^{3/4}\rceil
 \le\lambda^{3/4}+1
 \le2\lambda^{3/4}.
\]
Consequently, we obtain
\[
 N_N(\lambda)
 \le N_D\!\left(
 \lambda(1-c\lambda^{-1/4})^{-2}
 \right)
 +2\lambda^{3/4}.
\]
\end{proof}

Integrating the estimate in Lemma~\ref{lem:ND-comparison},
we obtain the following bound for the difference
of the first Riesz means.

\begin{lemma}\label{lem:riesz-difference}
There exist constants $C>0$ and $\Lambda\ge1$
such that, for every $\lambda\ge\Lambda$, we have
\[
 0\le M_N(\lambda)-M_D(\lambda)
 \le C\lambda^{s+3/4}.
\]
\end{lemma}

\begin{proof}
Since $a_i=p_ir_i^{2-d}\ge p_i$
for $1\le i\le m$, we have
$\sum_{i=1}^m a_i\ge1$, and hence $s\ge1$.

By Lemma~\ref{lem:ND-comparison}, we may fix
constants $c>0$ and $\Lambda_1\ge1$
satisfying its conclusion.
By Corollary~\ref{cor:power}, there exist
$C_0,\lambda_0>0$ such that, for every
$\lambda\ge\lambda_0$, we have
\[
 N_D(\lambda)\le C_0\lambda^s.
\]
We may then choose
$\Lambda\ge\max\{1,\Lambda_1,\lambda_0\}$
such that $c\Lambda^{-1/4}\le\frac{1}{2}$.
Using the elementary inequality $(1-x)^{-2}\le1+8x$ for
$0\le x\le\frac{1}{2}$ and the monotonicity of $N_D$,
we obtain, for every $t\ge\Lambda$,
\[
\begin{aligned}
 N_N(t)-N_D(t)
 &\le N_D\left(t(1-ct^{-1/4})^{-2}\right)
       -N_D(t)+2t^{3/4}\\
 &\le N_D(t+8ct^{3/4})-N_D(t)
       +2t^{3/4}.
\end{aligned}
\]

We fix $\lambda\ge\Lambda$
and set $\tau_\lambda:=8c\lambda^{3/4}$.
For $\Lambda\le t\le\lambda$, we have
$8ct^{3/4}\le\tau_\lambda$.
Consequently, monotonicity gives
\begin{align*}
 &\int_\Lambda^\lambda
 \bigl(N_D(t+8ct^{3/4})-N_D(t)\bigr)\,dt\\
 &\quad\le
 \int_\Lambda^\lambda
 \bigl(N_D(t+\tau_\lambda)-N_D(t)\bigr)\,dt\\
 &\quad=
 \int_\lambda^{\lambda+\tau_\lambda}N_D(u)\,du
 -\int_\Lambda^{\Lambda+\tau_\lambda}N_D(u)\,du\\
 &\quad\le
 \tau_\lambda N_D(\lambda+\tau_\lambda).
\end{align*}
Since $\lambda\ge1$, we have
$\lambda+\tau_\lambda\le(1+8c)\lambda$.
By Corollary~\ref{cor:power}, we obtain
\[
\begin{aligned}
 \tau_\lambda N_D(\lambda+\tau_\lambda)
 &\le 8cC_0\lambda^{3/4}
       (\lambda+\tau_\lambda)^s\\
 &\le 8cC_0(1+8c)^s\lambda^{s+3/4}.
\end{aligned}
\]

Integrating the counting-function comparison and
using the preceding estimates, we obtain
\[
\begin{aligned}
 M_N(\lambda)-M_D(\lambda)
 &\le M_N(\Lambda)-M_D(\Lambda)
      +\tau_\lambda N_D(\lambda+\tau_\lambda)
      +2\int_\Lambda^\lambda t^{3/4}\,dt\\
 &\le M_N(\Lambda)-M_D(\Lambda)
      +8cC_0(1+8c)^s\lambda^{s+3/4}
      +\frac{8}{7}\lambda^{7/4}.
\end{aligned}
\]
Since $s\ge1$ and $\lambda\ge1$,
the upper bound follows with
\[
 C:=M_N(\Lambda)-M_D(\Lambda)
    +8cC_0(1+8c)^s+\frac{8}{7}.
\]
The lower bound follows from
$N_D\le N_N$ in Lemma~\ref{lem:bracketing}.
\end{proof}

The preceding estimates allow us to apply
Theorem~\ref{thm:key-renewal} and obtain
the following asymptotics for the first Riesz means.

\begin{lemma}\label{lem:riesz-renewal}
Let
\[
 A:=\frac{1}{\displaystyle\sum_{i=1}^m a_i^s(-\log a_i)}
 \int_0^\infty \Psi(\lambda)\lambda^{-s-2}\,d\lambda.
\]
Then we have $0<A<\infty$ and, as $\lambda\to\infty$,
\[
 M_D(\lambda)\sim M_N(\lambda)\sim A\lambda^{s+1}.
\]
\end{lemma}

\begin{proof}
We set
\[
 \mu:=\sum_{i=1}^m a_i^s\delta_{-\log a_i},
\]
where $\delta_x$ is the Dirac measure at $x$.
By Lemma~\ref{lem:riesz-equation},
for every $t\in\R$, we have
\[
 F(t)=g(t)+\int_0^\infty F(t-u)\,d\mu(u).
\]
Thus condition~\textup{(\ref{kr:equation})}
of Theorem~\ref{thm:key-renewal} is satisfied.
It remains to verify
conditions~\textup{(\ref{kr:measure})}--\textup{(\ref{kr:solution})}.

We first verify condition~\textup{(\ref{kr:measure})}.
By \aref{scaling} and $\sum_{i=1}^m a_i^s=1$,
$\mu$ is a probability measure on $(0,\infty)$,
and
\[
 \int_0^\infty u\,d\mu(u)
 =\sum_{i=1}^m a_i^s(-\log a_i)\in(0,\infty).
\]
Its support generates a dense additive
subgroup of $\R$ by \aref{nonarith}.
Hence condition~\textup{(\ref{kr:measure})}
is satisfied.

We next verify condition~\textup{(\ref{kr:forcing})}.
By Lemma~\ref{lem:riesz-equation}, $\Psi$ is
continuous and non-negative.
Hence $g$ is continuous and non-negative.
We set $t_0:=\log\lambda_1^D$.
Since $M_D(\lambda)=0$ for
$0\le\lambda\le\lambda_1^D$ and $0<a_i<1$,
we have $g(t)=0$ for every $t\le t_0$.
The integrated inequalities in
Lemma~\ref{lem:bracketing} give
\[
 0\le\Psi(\lambda)
 \le\sum_{i=1}^m a_i^{-1}
 \bigl(M_N(a_i\lambda)-M_D(a_i\lambda)\bigr)
\]
for every $\lambda\ge0$.
By Lemma~\ref{lem:riesz-difference}, we may fix
$C_0>0$ and $\Lambda_0\ge1$ such that,
for every $u\ge\Lambda_0$, we have
\[
 M_N(u)-M_D(u)\le C_0u^{s+3/4}.
\]
We define $C_1:=C_0\sum_{i=1}^m a_i^{s-1/4}$.
For every
$\lambda\ge\frac{\Lambda_0}{\min_{1\le i\le m}a_i}$,
we have $a_i\lambda\ge\Lambda_0$
for every $i\in\{1,\ldots,m\}$.
Consequently,
\[
 0\le\Psi(\lambda)
 \le C_0\sum_{i=1}^m
       a_i^{-1}(a_i\lambda)^{s+3/4}
 =C_1\lambda^{s+3/4}.
\]
By the definition of $g$, this yields
\[
 0\le g(t)\le C_1e^{-t/4}
\]
for every
$t\ge\log\left(
\frac{\Lambda_0}{\min_{1\le i\le m}a_i}
\right)$.
The exponential bound ensures that the positive tails
of the upper Riemann sums tend to zero uniformly
for all sufficiently small mesh sizes.
The continuity of $g$ ensures Riemann integrability
on every compact interval.
Since $g$ also vanishes for $t\le t_0$, these properties
show that $g$ is directly Riemann integrable.
Thus condition~\textup{(\ref{kr:forcing})}
is satisfied.

We finally verify condition~\textup{(\ref{kr:solution})}.
Since $M_D$ is continuous and non-negative,
$F$ is continuous and non-negative.
We have $F(t)=0$ for every $t\le t_0$.
Since $F$ is continuous, it is locally bounded
and measurable.
Thus condition~\textup{(\ref{kr:solution})}
is satisfied.

All assumptions of Theorem~\ref{thm:key-renewal}
are therefore satisfied, and we obtain
\[
 \lim_{t\to\infty}F(t)
 =
 \frac{\displaystyle\int_\R g(u)\,du}
      {\displaystyle\sum_{i=1}^m a_i^s(-\log a_i)}.
\]
The substitution $\lambda=e^u$ gives
\[
 \int_\R g(u)\,du
 =\int_0^\infty
   \Psi(\lambda)\lambda^{-s-2}\,d\lambda.
\]
Since $\Psi$ is continuous, vanishes for
$0\le\lambda\le\lambda_1^D$, and satisfies
\[
 0\le\Psi(\lambda)\lambda^{-s-2}
 \le C_1\lambda^{-5/4}
\]
for all sufficiently large $\lambda$,
the integral defining $A$ is finite.
By \aref{scaling}, for every $\lambda$ in the
non-empty interval
\[
 \left(\lambda_1^D,
       \frac{\lambda_1^D}{\max_{1\le i\le m}a_i}\right),
\]
we have $M_D(a_i\lambda)=0$
for every $i\in\{1,\ldots,m\}$,
whereas $M_D(\lambda)>0$.
Hence $\Psi(\lambda)=M_D(\lambda)>0$,
which yields $0<A<\infty$.

We have proved that $F(t)\to A$ as $t\to\infty$.
By the definition of $F$, this gives
$M_D(\lambda)\sim A\lambda^{s+1}$.
Finally, Lemma~\ref{lem:riesz-difference} gives
\[
 0\le
 \frac{M_N(\lambda)-M_D(\lambda)}{\lambda^{s+1}}
 \le C_0\lambda^{-1/4}
\]
for every $\lambda\ge\Lambda_0$.
The right-hand side tends to zero, so
$M_N(\lambda)\sim A\lambda^{s+1}$ as well.
\end{proof}

The asymptotics for the first Riesz means in
Lemma~\ref{lem:riesz-renewal}, together with
the monotonicity of the counting functions,
yield the following theorem.

\begin{theorem}[Weyl asymptotics]\label{thm:main}
Let
\[
 C:=\frac{s+1}{\displaystyle\sum_{i=1}^m a_i^s(-\log a_i)}
 \int_0^\infty \Psi(\lambda)\lambda^{-s-2}\,d\lambda.
\]
Then we have $0<C<\infty$ and, as $\lambda\to\infty$,
\[
 N_D(\lambda)\sim N_N(\lambda)\sim C\lambda^s.
\]
\end{theorem}

\begin{proof}
By Lemma~\ref{lem:riesz-renewal}, we have
$0<C<\infty$ and
\[
 M_D(\lambda)\sim M_N(\lambda)
 \sim\frac{C}{s+1}\lambda^{s+1}
\]
as $\lambda\to\infty$.

We fix $B\in\{D,N\}$ and $\theta>1$.
For every $\lambda>0$, monotonicity of $N_B$ gives
\[
 \frac{M_B(\lambda)-M_B(\theta^{-1}\lambda)}
      {(1-\theta^{-1})\lambda}
 \le N_B(\lambda)
 \le
 \frac{M_B(\theta\lambda)-M_B(\lambda)}
      {(\theta-1)\lambda}.
\]
Dividing by $C\lambda^s$ and using the
Riesz-mean asymptotics in
Lemma~\ref{lem:riesz-renewal}, we obtain
\[
 \frac{1-\theta^{-(s+1)}}
      {(s+1)(1-\theta^{-1})}
 \le
 \liminf_{\lambda\to\infty}
 \frac{N_B(\lambda)}{C\lambda^s}
 \le
 \limsup_{\lambda\to\infty}
 \frac{N_B(\lambda)}{C\lambda^s}
 \le
 \frac{\theta^{s+1}-1}
      {(s+1)(\theta-1)}.
\]
Both outer expressions tend to one as
$\theta\downarrow1$.
Since $\theta>1$ was arbitrary, it follows that
\[
 \lim_{\lambda\to\infty}
 \frac{N_B(\lambda)}{C\lambda^s}=1.
\]
Since $B\in\{D,N\}$ was arbitrary,
the assertion follows.
\end{proof}

\section{Examples}
\label{sec:examples}
We give two examples satisfying the standing
assumptions \arange{domain}{nonarith}
in dimensions two and three.

\begin{example}
\label{ex:square}
We set $Q:=(0,1)^2$.
For $i,j\in\{0,1\}$, we define the similarities
$S_{ij}:\R^2\to\R^2$ and their weights by
\[
 S_{ij}(x):=\frac{x}{3}
 +\frac{1}{12}(1,1)+\frac{1}{2}(i,j),
 \qquad
 p_{ij}:=\frac{2^{i+j}}{9}.
\]
Let $\nu$ be the unique Borel probability measure
on $\R^2$ satisfying
\[
 \nu=\sum_{(i,j)\in\{0,1\}^2}p_{ij}(S_{ij})_*\nu.
\]
We set $K:=\supp\nu$.
The measure $\nu$ is the product of two copies
of the push-forward of the self-similar measure
on the middle-third Cantor set with weights
$\frac{1}{3}$ and $\frac{2}{3}$
under the affine map
$t\mapsto\frac{1}{8}+\frac{3}{4}t$.

We now verify the standing assumptions.
The square $Q$ satisfies \aref{domain} and
\aref{poincare}.
All contraction ratios equal $\frac{1}{3}$.
In each coordinate, the image of $[0,1]$
is one of the intervals
\[
 \left[\frac{1}{12},\frac{5}{12}\right],
 \qquad
 \left[\frac{7}{12},\frac{11}{12}\right].
\]
These intervals are disjoint and compactly
contained in $(0,1)$.
Hence the image closures $S_{ij}(\overline Q)$
are pairwise disjoint and compactly contained
in $Q$, which verifies \aref{similarities}.
The weights are positive and satisfy
\(
 \sum_{(i,j)\in\{0,1\}^2}p_{ij}=1,
\)
so \aref{measure} holds.

Since $d=2$, the spectral scaling factors are
\[
 a_{ij}=p_{ij}=\frac{2^{i+j}}{9}.
\]
Hence $0<a_{ij}\le\frac{4}{9}<1$, which verifies
\aref{scaling}.
The product description of $\nu$ gives
\[
 K\subset\left[\frac{1}{8},\frac{7}{8}\right]^2
 \Subset Q,
\]
so \aref{support} holds.

The scaling factors include
$a_{00}=\frac{1}{9}$ and $a_{10}=\frac{2}{9}$.
We have
$\frac{\log9}{\log9-\log2}\notin\mathbb Q$.
Indeed, a rational ratio would imply
$9^k=\bigl(\frac{9}{2}\bigr)^\ell$
for some positive integers $k,\ell$,
contradicting unique prime factorisation.
Hence \aref{nonarith} holds.

Since $\sum_{(i,j)\in\{0,1\}^2}a_{ij}=1$,
the spectral exponent is $s=1$.
Theorem~\ref{thm:main} therefore gives
\[
 N_D(\lambda)\sim N_N(\lambda)\sim C\lambda
\]
as $\lambda\to\infty$ for some $C>0$.
\end{example}

\begin{example}
\label{ex:higher}
We set $Q:=(0,1)^3$.
For $i,j,k\in\{0,1\}$, we define the similarities
$S_{ijk}:\R^3\to\R^3$ and their weights by
\[
 S_{ijk}(x):=\frac{x}{3}
 +\frac{1}{12}(1,1,1)+\frac{1}{2}(i,j,k),
 \qquad
 p_{ijk}:=\frac{2^{i+j+k}}{27}.
\]
Let $\nu$ be the unique Borel probability measure
on $\R^3$ satisfying
\[
 \nu=\sum_{(i,j,k)\in\{0,1\}^3}
 p_{ijk}(S_{ijk})_*\nu.
\]
We set $K:=\supp\nu$.
The measure $\nu$ is the product of three copies
of the push-forward of the self-similar measure
on the middle-third Cantor set with weights
$\frac{1}{3}$ and $\frac{2}{3}$
under the affine map
$t\mapsto\frac{1}{8}+\frac{3}{4}t$.

By the same argument as in
Example~\ref{ex:square},
\arange{domain}{measure} and \aref{support} hold.
Since $d=3$, the spectral scaling factors are
\[
 a_{ijk}=3p_{ijk}=\frac{2^{i+j+k}}{9}.
\]
Hence $0<a_{ijk}\le\frac{8}{9}<1$,
which verifies \aref{scaling}.
Since $a_{000}=\frac{1}{9}$ and
$a_{100}=\frac{2}{9}$,
\aref{nonarith} follows from
Example~\ref{ex:square}.
Thus all the standing assumptions hold.

We have
\[
 \sum_{(i,j,k)\in\{0,1\}^3}a_{ijk}^3
 =\frac{(1+2^3)^3}{9^3}=1.
\]
Hence the spectral exponent is $s=3$.
Theorem~\ref{thm:main} therefore gives
\[
 N_D(\lambda)\sim N_N(\lambda)\sim C\lambda^3
\]
as $\lambda\to\infty$ for some $C>0$.
\end{example}

In Example~\ref{ex:square}, the spectral exponent
$s=1$ coincides with the exponent $d/2$ in the
classical Weyl law for the Laplacian.
In contrast, in Example~\ref{ex:higher},
the spectral exponent $s=3$ is strictly greater
than $d/2=3/2$.

\appendix
\section{Proofs of auxiliary results}
\label{app:proofs}

We give the proofs of the auxiliary results
stated without proof in Section~\ref{sec:setting}.

\begin{proof}[Proof of Lemma~\ref{lem:ns-compact}]
\begin{enumerate}[label=\textup{(\roman*)},leftmargin=*,
                  itemsep=0.6em]
\item
By \aref{similarities}, the similarities satisfy
the open set condition with the bounded open set $Q$.
Condition \aref{scaling} ensures that every $p_ir_i^{2-d}$ is less than one.
Therefore, \cite[Proposition~1]{NS95} gives
a compact linear operator
\[
 \iota_\nu:H^1(\R^d)\longrightarrow L^2(\nu)
\]
which agrees with ordinary restriction on
smooth functions.
Since $C_c^\infty(\R^d)$ is dense in
$H^1(\R^d)$, this restriction property
uniquely determines $\iota_\nu$ among bounded
linear operators.

\item
Let $F\in H^1(\R^d)$ and
$\psi\in C_c^\infty(\R^d)$.
Since $C_c^\infty(\R^d)$ is dense in $H^1(\R^d)$,
we may choose $(F_n)_{n\ge1}\subset C_c^\infty(\R^d)$
converging to $F$ in $H^1(\R^d)$.
For every $n\ge1$, ordinary restriction gives
$\iota_\nu(\psi F_n)=\psi|_K\,\iota_\nu F_n$.
Multiplication by $\psi$ is continuous on
$H^1(\R^d)$, and multiplication by $\psi|_K$
is bounded on $L^2(\nu)$.
The boundedness of $\iota_\nu$ therefore
allows us to pass to the limit, yielding
$\iota_\nu(\psi F)=\psi|_K\,\iota_\nu F$.
\end{enumerate}
\end{proof}

\begin{proof}[Proof of Lemma~\ref{lem:trace}]
\begin{enumerate}[label=\textup{(\roman*)},leftmargin=*,
                  itemsep=0.6em]
\item
By \aref{support}, we may choose
$\chi\in C_c^\infty(Q)$ such that
$\chi=1$ on a neighbourhood of $K$.
For $f\in H^1(Q)$, we write $E_0(\chi f)$ for
the extension by zero to $\R^d$, and we define
$\iota_N f:=\iota_\nu(E_0(\chi f))$.
Since $\chi\in C_c^\infty(Q)$, the map
$f\mapsto E_0(\chi f)$ is bounded from
$H^1(Q)$ to $H^1(\R^d)$.
Its composition with the compact operator
$\iota_\nu$ in Lemma~\ref{lem:ns-compact}
shows that $\iota_N$ is compact.

Let $f\in H^1(Q)$ admit a smooth representative
on an open neighbourhood of $K$.
By \aref{support} and the choice of $\chi$,
we may choose $\eta\in C_c^\infty(Q)$ equal to one
near $K$ and supported where $\chi=1$
and $f$ is smooth.
By Lemma~\ref{lem:ns-compact}\textup{(ii)},
we have
\[
 \iota_N f
 =\iota_\nu(\eta E_0(\chi f))
 =\iota_\nu(E_0(\eta f))
 =f|_K.
\]

Since $C^\infty(Q)\cap H^1(Q)$ is dense in
$H^1(Q)$, the restriction property
uniquely determines $\iota_N$ among bounded
linear operators.
The definition is therefore independent
of the choice of $\chi$.

\item
Suppose that $f,g\in H^1(Q)$ agree
almost everywhere on an open neighbourhood
$U$ of $K$.
By \aref{support}, we may choose
$\eta\in C_c^\infty(Q)$ such that
$\eta=1$ near $K$ and $\supp\eta\subset U$.
Then we have $\eta E_0(\chi(f-g))=0$
in $H^1(\R^d)$.
By Lemma~\ref{lem:ns-compact}\textup{(ii)},
we obtain
\begin{align*}
 \iota_N(f-g)
 &=\iota_\nu(E_0(\chi(f-g)))\\
 &=\iota_\nu(\eta E_0(\chi(f-g)))\\
 &=0.
\end{align*}
Thus we have $\iota_N f=\iota_N g$.

\item
Let $f\in H^1(Q)$ and
$\psi\in C^\infty(\R^d)$ satisfy the stated
boundedness condition.
Since $K\cup\supp\chi$ is compact, we may choose
$\theta\in C_c^\infty(\R^d)$ equal to one on
a neighbourhood of $K\cup\supp\chi$.
We set $\varphi:=\theta\psi$.
Then we have $\varphi\in C_c^\infty(\R^d)$ and
$E_0(\chi\psi f)=\varphi E_0(\chi f)$.
Applying Lemma~\ref{lem:ns-compact}\textup{(ii)},
we obtain
\[
\begin{aligned}
 \iota_N(\psi f)
 &=\iota_\nu(\varphi E_0(\chi f))\\
 &=\varphi|_K\,\iota_\nu(E_0(\chi f))\\
 &=\psi|_K\,\iota_N f.
\end{aligned}
\]

\item
The restriction
$\iota_D=\iota_N|_{H_0^1(Q)}$ is uniquely
determined and compact because $\iota_N$
is uniquely determined and compact.
Since multiplication by $\psi$ preserves
$H_0^1(Q)$, the multiplier identity
in \textup{(iii)} also holds for $\iota_D$.
\end{enumerate}
\end{proof}

\begin{proof}[Proof of Lemma~\ref{lem:energy-form}]
\begin{enumerate}[label=\textup{(\roman*)},leftmargin=*,
                  itemsep=0.6em]
\item
We show that, for each $B\in\{D,N\}$,
there exist constants $c_B,C_B>0$ such that
\[
 c_B\|f\|_{H^1(Q)}
 \le\|f\|_{\nu,B}
 \le C_B\|f\|_{H^1(Q)}
\]
for every $f\in H_B$.
The upper bound follows from the boundedness
of $\iota_B$.

For the reverse bound, first consider $B=D$.
By \aref{domain}, we may choose a ball $B_0$ with
$\overline Q\subset B_0$.
For $f\in H_0^1(Q)$, its extension by zero belongs
to $H_0^1(B_0)$.
The usual Poincar\'e inequality on $B_0$ gives
a constant $C>0$ such that
\[
 \|f\|_{L^2(Q)}
 \le C\|\nabla f\|_{L^2(Q)}
\]
for every $f\in H_0^1(Q)$.
Consequently,
\[
 \|f\|_{H^1(Q)}
 \le (1+C^2)^{1/2}\|\nabla f\|_{L^2(Q)}
 \le (1+C^2)^{1/2}\|f\|_{\nu,D}.
\]

For $B=N$, we take $f\in H^1(Q)$ and set $c:=(f)_Q$.
We set $P:=(1+C_{\mathrm{PW}}^2)^{1/2}$.
By \aref{poincare},
\[
 \|f-c\|_{H^1(Q)}
 \le P\|\nabla f\|_{L^2(Q)}.
\]
Since $\iota_N$ is bounded, there exists $C>0$
such that
\[
 \|\iota_Ng\|_{L^2(\nu)}
 \le C\|g\|_{H^1(Q)}
\]
for every $g\in H^1(Q)$.
Since $\nu$ is a probability measure and
$\iota_N1=1$, we obtain
\begin{align*}
 |c|
 &=\|c\|_{L^2(\nu)}\\
 &\le\|\iota_Nf\|_{L^2(\nu)}
      +\|\iota_N(f-c)\|_{L^2(\nu)}\\
 &\le\|\iota_Nf\|_{L^2(\nu)}
      +CP\|\nabla f\|_{L^2(Q)}.
\end{align*}
Combining these estimates,
we obtain
\begin{align*}
 \|f\|_{H^1(Q)}
 &\le\|f-c\|_{H^1(Q)}+|c||Q|^{1/2}\\
 &\le P(1+C|Q|^{1/2})\|\nabla f\|_{L^2(Q)}
      +|Q|^{1/2}\|\iota_Nf\|_{L^2(\nu)}\\
 &\le\bigl(P(1+C|Q|^{1/2})+|Q|^{1/2}\bigr)
      \|f\|_{\nu,N}.
\end{align*}
Thus the two norms are equivalent on $H_B$
for both boundary conditions.
In particular, $H_B$ is a Hilbert space with inner product
\[
 \langle f,g\rangle_{\nu,B}
 :=\int_Q\nabla f\cdot\nabla g\,dx
  +\langle\iota_Bf,\iota_Bg\rangle_{L^2(\nu)}.
\]

\item
The kernel $Z_B$ is closed because $\iota_B$
is bounded. Since $\iota_Bz=0$ for every
$z\in Z_B$, the orthogonal complement of
$Z_B$ with respect to
$\langle\cdot,\cdot\rangle_{\nu,B}$
is $V_B$ by its definition.
Hence we have $H_B=V_B\oplus Z_B$.

\item
By (ii), the restriction of
$\iota_B$ to $V_B$ is injective.
Hence the defining expression for $\mathcal E_B$
depends only on its arguments, so $\mathcal E_B$
is well-defined.
For every $v\in V_B$, we have
$\mathcal E_B(\iota_Bv,\iota_Bv)=\int_Q|\nabla v|^2\,dx\ge0$.
Thus $\mathcal E_B$ is non-negative.

\item
By \aref{support}, we have $K\Subset Q$.
Continuous functions on $K$ are dense in
$L^2(\nu)$, and restrictions of
$C_c^\infty(Q)$ are uniformly dense in $C(K)$.

By Lemma~\ref{lem:trace}\textup{(i), (iv)},
we have $\iota_Bf=f|_K$ for every
$f\in C_c^\infty(Q)$.
Hence $\iota_B(H_B)$ is dense in $L^2(\nu)$.
By \textup{(ii)}, we have
$\iota_B(H_B)=\iota_B(V_B)$.
Hence $\iota_B(V_B)$ is dense in $L^2(\nu)$.

\item
For every $v\in V_B$, the form norm satisfies
\[
 \bigl(
 \mathcal E_B(\iota_Bv,\iota_Bv)
 +\|\iota_Bv\|_{L^2(\nu)}^2
 \bigr)^{1/2}
 =\|v\|_{\nu,B}.
\]
By (i) and (ii), $V_B$ is a closed subspace
of the Hilbert space
$(H_B,\|\cdot\|_{\nu,B})$ and is therefore
complete.

Since $\iota_B$ identifies $V_B$
isometrically with $\dom\mathcal E_B$
equipped with the form norm,
the form $\mathcal E_B$ is closed.

\item
Let $(u_j)_{j\ge1}$ be bounded in the
form norm, and write
$u_j=\iota_Bv_j$ with $v_j\in V_B$.

By (v), the form norm of $u_j$ equals
$\|v_j\|_{\nu,B}$.
The norm equivalence in (i) therefore
makes $(v_j)_{j\ge1}$ bounded in $H_B$.

Since $\iota_B:H_B\to L^2(\nu)$ is compact,
there exists a subsequence of
$(u_j)_{j\ge1}$ converging in $L^2(\nu)$.
This proves the compactness of the
form-domain embedding.
\end{enumerate}
\end{proof}

\begin{proof}[Proof of Lemma~\ref{lem:scaling}]
Let $B\in\{D,N\}$ and $i\in\{1,\ldots,m\}$.
Composition with $S_i$ maps $H_B(Q_i)$
isomorphically onto $H_B$.
For $u\in H_B(Q_i)$, we set $v:=u\circ S_i$.
The change-of-variables formula gives
\[
 \int_{Q_i}|\nabla u|^2\,dx
 =r_i^{d-2}\int_Q|\nabla v|^2\,dx.
\]
By the definition of $\iota_{B,i}$ and
$\nu_i=p_i(S_i)_*\nu$, we have
\[
 \|\iota_{B,i}u\|_{L^2(\nu_i)}^2
 =p_i\|\iota_Bv\|_{L^2(\nu)}^2.
\]
The scaling identities show that the local
Rayleigh quotient is $a_i^{-1}$ times the global
Rayleigh quotient under $u\mapsto u\circ S_i$.
The min--max principle therefore implies that
the local eigenvalues, counted with multiplicity,
are $a_i^{-1}\lambda_n^B$ for $n\ge1$.
Hence we have $N_{B,i}(\lambda)=N_B(a_i\lambda)$ for every $\lambda \ge 0$.
\end{proof}

\begin{proof}[Proof of Lemma~\ref{lem:bracketing}]
For each $i\in\{1,\ldots,m\}$, we set $K_i:=S_i(K)$.
By \aref{similarities} and \aref{support}, the sets $K_i$
are pairwise disjoint, $K=\bigcup_iK_i$ and
$\nu=\sum_i\nu_i$.

For every $f\in H^1(Q)$, the identity
\[
 \iota_{N,i}(f|_{Q_i})
 =(\iota_Nf)|_{K_i}
\]
holds in $L^2(\nu_i)$.
This equality holds for smooth functions
by Lemma~\ref{lem:trace}\textup{(i)}
and the definition of $\iota_{N,i}$,
and extends to $H^1(Q)$ by density and boundedness.
Similarly, if $u\in H_0^1(Q_i)$ and $\widetilde u$
denotes its extension by zero to $Q$, then
$\iota_D\widetilde u$ agrees with $\iota_{D,i}u$
on $K_i$ and vanishes on every $K_j$ with $j\ne i$.
This follows by approximation with functions in
$C_c^\infty(Q_i)$.

We first prove the Dirichlet lower bound.
For each $i$, let $G_{D,i}(\lambda)\subset V_{D,i}$
be the subspace corresponding under $\iota_{D,i}$
to the local Dirichlet eigenfunctions with
eigenvalues at most $\lambda$. This space has dimension $N_{D,i}(\lambda)$,
and every $u\in G_{D,i}(\lambda)$ satisfies
\[
 \int_{Q_i}|\nabla u|^2\,dx
 \le\lambda\|\iota_{D,i}u\|_{L^2(\nu_i)}^2.
\]
Let $G_D(\lambda)\subset H_0^1(Q)$ be the sum
of the zero extensions of these spaces.
The disjointness of the cells makes this sum direct,
so $\dim G_D(\lambda)=\sum_iN_{D,i}(\lambda)$.
Both the gradient energies and the squared
$L^2(\nu)$ norms add over the cells.
Consequently, every $f\in G_D(\lambda)$ satisfies
$\int_Q|\nabla f|^2\,dx
\le\lambda\|\iota_Df\|_{L^2(\nu)}^2$.
The min--max principle and Lemma~\ref{lem:scaling}
give $\sum_{i=1}^mN_D(a_i\lambda)\le N_D(\lambda)$.

The middle inequality follows from
$H_0^1(Q)\subset H^1(Q)$ and
$\iota_D=\iota_N|_{H_0^1(Q)}$.
By the min--max principle, we have
$\lambda_n^N\le\lambda_n^D$ for every $n\ge1$,
and hence $N_D(\lambda)\le N_N(\lambda)$.

Let $G_N(\lambda)\subset V_N$ be the subspace
corresponding under $\iota_N$ to the Neumann
eigenfunctions with eigenvalues at most $\lambda$.
Then we have $\dim G_N(\lambda)=N_N(\lambda)$, and every
$f\in G_N(\lambda)$ satisfies
$\int_Q|\nabla f|^2\,dx
\le\lambda\|\iota_Nf\|_{L^2(\nu)}^2$.

We define the restriction map
$T:G_N(\lambda)\to\bigoplus_{i=1}^mH^1(Q_i)$ by
\[
 Tf:=(f|_{Q_1},\ldots,f|_{Q_m})
\]
for every $f\in G_N(\lambda)$.
Using the trace identity, the disjoint decomposition
$K=\bigcup_iK_i$ and the pairwise disjointness of the
sets $Q_i$, we obtain
\[
 \begin{aligned}
 \sum_{i=1}^m\|\iota_{N,i}(f|_{Q_i})\|_{L^2(\nu_i)}^2
 &=\|\iota_Nf\|_{L^2(\nu)}^2,\\
 \sum_{i=1}^m\int_{Q_i}|\nabla f|^2\,dx
 &\le\int_Q|\nabla f|^2\,dx.
 \end{aligned}
\]
If $Tf=0$, the first identity implies $\iota_Nf=0$.
By Lemma~\ref{lem:energy-form}\textup{(ii)},
$\iota_N$ is injective on $V_N$, so $f=0$.
Thus $T$ is injective, and we have
$\dim T(G_N(\lambda))=N_N(\lambda)$.

The energy estimate on $G_N(\lambda)$ and the
preceding norm and energy comparisons imply that
every element $(u_1,\ldots,u_m)\in T(G_N(\lambda))$
satisfies
\[
 \sum_{i=1}^m\int_{Q_i}|\nabla u_i|^2\,dx
 \le\lambda\sum_{i=1}^m
 \|\iota_{N,i}u_i\|_{L^2(\nu_i)}^2.
\]
Applying the min--max principle to the direct sum
of the local Neumann forms, we obtain
$N_N(\lambda)\le\sum_iN_{N,i}(\lambda)$.
Lemma~\ref{lem:scaling} therefore gives
$N_N(\lambda)\le\sum_{i=1}^mN_N(a_i\lambda)$.
\end{proof}

\begin{proof}[Proof of Corollary~\ref{cor:power}]
We set $a_{\min}:=\min_i a_i>0$.
For a finite word $w=i_1\cdots i_k$, we define
$a_w:=\prod_{j=1}^k a_{i_j}$, with $a_\varnothing:=1$.
For a non-empty word $w$, we let $w^-$ denote the word
obtained by deleting its final symbol.

Since $a_{\min}>0$, we may choose
$L>\frac{\lambda_1^D}{a_{\min}}$.
For $\lambda\ge L$, we set
\[
 \mathcal W_\lambda
 :=\left\{
 w\in\bigcup_{k\ge1}\{1,\ldots,m\}^k:
 a_w\lambda<L\le a_{w^-}\lambda
 \right\}.
\]
Since $0<a_i<1$ for every $i$, each infinite word
has exactly one prefix in $\mathcal W_\lambda$,
and the lengths of these prefixes are uniformly
bounded. Hence $\mathcal W_\lambda$ is finite.
The identity $\sum_i a_i^s=1$ gives
$\sum_{w\in\mathcal W_\lambda}a_w^s=1$.

For every $w\in\mathcal W_\lambda$, we have
$a_{\min}L\le a_w\lambda<L$.
It follows that
\[
 \left(\frac{\lambda}{L}\right)^s
 \le\#\mathcal W_\lambda
 \le\left(\frac{\lambda}{a_{\min}L}\right)^s.
\]

Iterating the bracketing inequalities in
Lemma~\ref{lem:bracketing}
until each branch reaches $\mathcal W_\lambda$ gives
\[
 \sum_{w\in\mathcal W_\lambda}N_D(a_w\lambda)
 \le N_D(\lambda)\le N_N(\lambda)
 \le\sum_{w\in\mathcal W_\lambda}N_N(a_w\lambda).
\]
By the choice of $L$ and monotonicity,
we have $N_D(a_w\lambda)\ge1$ and
$N_N(a_w\lambda)\le N_N(L)$ for every
$w\in\mathcal W_\lambda$.
Consequently, we obtain
\[
 \left(\frac{\lambda}{L}\right)^s
 \le N_D(\lambda)\le N_N(\lambda)
 \le N_N(L)
 \left(\frac{\lambda}{a_{\min}L}\right)^s.
\]
These are the required two-sided bounds.
Taking logarithms, dividing by $\log\lambda$,
and letting $\lambda\to\infty$ gives the stated limits.
\end{proof}
%%%%%%%%%%%%%%%%%%%%%%%%%%%%%%%%%%%%%%%%%%%%%%%%%%%%
%%%Acknowledgements 
%%%%%%%%%%%%%%%%%%%%%%%%%%%%%%%%%%%%%%%%%%%%%%%%%%%%
\medskip
\noindent\textbf{Acknowledgements.}
The author would like to thank
Marc Kesseb\"ohmer and Sabrina Kombrink
for their valuable comments.
The work was made possible with the support of a scholarship
from the German Academic Exchange Service (DAAD).

%%%%%%%%%%%%%%%%%%%%%%%%%%%%%%%%%%%%%%%%%%%%%%%%%%%%
%%%References
%%%%%%%%%%%%%%%%%%%%%%%%%%%%%%%%%%%%%%%%%%%%%%%%%%%%

\medskip
\noindent\textbf{Declaration of generative AI.}
During the preparation of this manuscript, ChatGPT (OpenAI)
was used to improve the English language and assist with
\LaTeX{} formatting.
The author reviewed and edited the content as needed
and takes full responsibility for the published article.

\end{document}